\documentclass[12pt]{article}
\usepackage[T1]{fontenc}
\usepackage{lmodern}
\usepackage{mathpazo}
\usepackage{microtype}
\usepackage[hmargin=0.95in,vmargin=0.85in]{geometry}
\usepackage{needspace}
\usepackage{mathtools,amssymb,amsthm}
\usepackage[shortlabels]{enumitem}
\usepackage{xcolor}

\definecolor{linkgreen}{rgb}{0,0.35,0.12}
\usepackage[colorlinks=true,linkcolor=linkgreen,citecolor=linkgreen,urlcolor=linkgreen]{hyperref}
\usepackage[capitalize,nameinlink]{cleveref}
\newtheoremstyle{boldnote}{}{}{\itshape}{}{\bfseries}{.}{ }
  {\thmname{#1}\thmnumber{ #2}\thmnote{ (#3)}}
\theoremstyle{boldnote}
\newtheorem{theorem}{Theorem}
\newtheorem{proposition}[theorem]{Proposition}
\newtheorem{lemma}[theorem]{Lemma}
\theoremstyle{definition}
\newtheorem{remark}[theorem]{Remark}
\crefname{enumi}{}{}
\Crefname{enumi}{}{}
\crefname{equation}{}{equations}

\newcommand{\norm}[1]{\lVert#1\rVert}
\newcommand{\scal}[2]{\langle#1,#2\rangle}
\newcommand{\tscal}[2]{\langle#1,#2\rangle}
\newcommand{\menge}[2]{\big\{#1\;\big|\;#2\big\}}
\newcommand{\doi}[1]{\href{https://doi.org/#1}{\nolinkurl{#1}}}
\setlist[enumerate]{label=(\roman*),ref=(\roman*),font=\normalfont,nosep,leftmargin=*}
\AtBeginDocument{%
  \setlength{\abovedisplayskip}{6pt plus 2pt minus 2pt}%
  \setlength{\belowdisplayskip}{6pt plus 2pt minus 2pt}%
  \setlength{\abovedisplayshortskip}{0pt plus 2pt}%
  \setlength{\belowdisplayshortskip}{4pt plus 2pt minus 2pt}%
}

\allowdisplaybreaks[1]
\title{\textsf{A short proof of Friedrichs angle duality}}
\author{
Heinz H.\ Bauschke\thanks{\raggedright
Mathematics, University
of British Columbia,
Kelowna, B.C.\ V1V~1V7, Canada.\\ E-mail:
\texttt{heinz.bauschke@ubc.ca}.},~~~
Amaan Khan\thanks{\raggedright
Mathematics, University
of British Columbia,
Kelowna, B.C.\ V1V~1V7, Canada.\\ E-mail:
\texttt{amaan.khan@ubc.ca}.},
~~~and~
Walaa M.\ Moursi\thanks{\raggedright
Combinatorics and Optimization, 
University of Waterloo, Waterloo, Ontario\ N2L~3G1, Canada.\\ 
 E-mail: \texttt{walaa.moursi@uwaterloo.ca}.}
}
\date{December 2, 2026}

\begin{document}
\maketitle
\begin{abstract}
We give an elementary proof that the Friedrichs angle between two closed
linear subspaces is unchanged when both subspaces are replaced by their
orthogonal complements. The proof uses a projection estimate and a density
argument, without any closedness assumption on the sum of the subspaces. 
We also recover the classical equivalence between positivity
of this angle and closedness of the sum of the subspaces. 
\end{abstract}

{\small
% Official MSC2020 descriptions (https://msc2020.org/MSC_2020.pdf):
% 46C05: Hilbert and pre-Hilbert spaces: geometry and topology
%        (including spaces with semidefinite inner product).
% 47A05: General (adjoints, conjugates, products, inverses, domains, ranges, etc.).
%        This code is in 47Axx: General theory of linear operators.

\par}

\bigskip

\medskip

\noindent
Friedrichs angle duality is a classical identity; see Deutsch's survey 
\cite{Deutsch1995} for a beautiful treatment. 
Our goal in this note is to provide a simple and direct proof of this identity.

Throughout, $X$ is a real Hilbert space with inner product
$\scal{\cdot}{\cdot}$ and induced norm $\norm{\cdot}$.
We denote the closed unit ball of $X$ by $B$.
For a closed linear subspace $E$, we write $P_E$ for the orthogonal
projector onto $E$. 
Following Friedrichs~\cite[Part~II, \S1.1, page~345]{Friedrichs1937},
we define the \emph{cosine of the Friedrichs angle} between closed linear
subspaces $E$ and $F$ of $X$ by
\begin{equation}\label{e:cos}
 c(E,F):=\sup\menge{|\tscal{x}{y}|}{x\in E\cap(E\cap F)^\perp\cap B,
 \;y\in F\cap(E\cap F)^\perp\cap B}.
\end{equation}
Note that, by symmetry and Cauchy--Schwarz, $c(E,F)=c(F,E)\in[0,1]$. 

\begin{proposition}
\label[proposition]{p:easy}
Let $E$ and $F$ be closed linear subspaces of $X$. 
Then
\begin{equation}
c(E,F)=\sup\menge{\norm{P_Fx}}{x\in E\cap(E\cap F)^\perp\cap B}.
\end{equation}
\end{proposition}
\begin{proof}
(See also Deutsch~\cite[Lemmas~7 and~10]{Deutsch1995}.) 
Fix $x\in E\cap(E\cap F)^\perp\cap B$. For $z\in E\cap F$,
we have 
$\scal{P_Fx}{z}=\scal{x}{P_Fz}=\scal{x}{z}=0$, so $P_Fx\in F\cap(E\cap F)^\perp$.
For $y\in F\cap(E\cap F)^\perp\cap B$, Cauchy--Schwarz gives
$|\scal{x}{y}|=|\scal{P_Fx}{y}|\leq\norm{P_Fx}$; 
equality holds for $y=P_Fx/\norm{P_Fx}$ if $P_Fx\neq0$ and for $y=0$ otherwise.
Thus $\max\menge{|\scal{x}{y}|}{y\in F\cap(E\cap F)^\perp\cap B}=\norm{P_Fx}$,
and the conclusion follows. 
\end{proof}

 \Needspace{7\baselineskip}
\begin{lemma}[Key Inequality]  
\label[lemma]{l:key} 
Let $M$ and $N$ be closed linear subspaces of $X$. 
Then 
\begin{equation}
c(M^\perp,N^\perp) \leq c(M,N). 
\end{equation}
\end{lemma}
\begin{proof}
Set $D:=M\cap(M\cap N)^\perp$. 
We claim that 
\begin{equation}\label{e:projected-estimate}
(\forall v\in P_{N^\perp}(D))\quad
\norm{P_{M^\perp}v}\leq c(M,N)\norm{v}.
\end{equation}
Take $x\in D$ and set $v:=P_{N^\perp}x$. 
If $x=0$, then $v=0$ and both sides of
\cref{e:projected-estimate} vanish. 
So we assume that $x\neq0$.
Because $v\in N^\perp$ and $x\in M$, Cauchy--Schwarz gives
\begin{equation}\label{e:projection-cs}
\norm{v}^2 = 
\scal{v}{P_{N^\perp}x}=\scal{v}{x} = \scal{v}{P_Mx}=\scal{P_Mv}{x}\leq\norm{P_Mv}\norm{x}.
\end{equation}
Also, $x/\norm{x}\in D\cap B$, so \cref{p:easy} gives
$\norm{P_Nx}/\norm{x}\leq c(M,N)$.
Using Pythagoras, \cref{e:projection-cs}, and the last inequality, 
we estimate 
\begin{align*}
\norm{P_{M^\perp}v}^2
&=\norm{v}^2-\norm{P_Mv}^2
 \leq \norm{v}^2\left(1-\frac{\norm{v}^2}{\norm{x}^2}\right)
=\norm{v}^2\frac{\norm{P_Nx}^2}{\norm{x}^2}
 \leq (c(M,N))^2\norm{v}^2.
\end{align*}
Taking square roots establishes \cref{e:projected-estimate}.

We now identify the closure of $P_{N^\perp}(D)$. 
Let $z\in N^\perp$.
Then $(\forall x\in D)$ $\scal{z}{P_{N^\perp}x}=\scal{z}{x}$. 
Hence $z\perp D$ 
$\Leftrightarrow$ 
$z\perp P_{N^\perp}(D)$.
Thus the orthogonal complement of $P_{N^\perp}(D)$, 
in the Hilbert space $N^\perp$, is $N^\perp\cap D^\perp$.
Since $M = D\oplus(M\cap N)$ and $z \perp (M\cap N)$, 
we have $z\perp D \Leftrightarrow z\perp M$, 
so $D^\perp\cap N^\perp = M^\perp\cap N^\perp$.
Taking orthogonal complements, again in $N^\perp$, thus yields 
\begin{equation}
\label{e:density}
\overline{P_{N^\perp}(D)}
=N^\perp\cap(M^\perp\cap N^\perp)^\perp.
\end{equation}
Because both sides of \cref{e:projected-estimate} are continuous in $v$, 
the estimate extends to the closure of $P_{N^\perp}(D)$. 
Using \cref{e:density} to identify this closure and restricting
to $v\in B$, we obtain
\begin{equation*}
\big(\forall v\in N^\perp\cap(M^\perp\cap N^\perp)^\perp\cap B\big)
\quad \norm{P_{M^\perp}v}\leq c(M,N)\norm{v} \leq c(M,N).
\end{equation*}
Therefore, symmetry of $c$ and \cref{p:easy} yield
\begin{align*}
c(M^\perp,N^\perp)&=c(N^\perp,M^\perp)\\
&=\sup\menge{\norm{P_{M^\perp}v}}{v\in N^\perp\cap(M^\perp\cap N^\perp)^\perp\cap B}
\leq c(M,N).\qedhere
\end{align*}
\end{proof}

\begin{theorem}[Friedrichs angle duality]\label{t:duality} 
Let $M$ and $N$ be closed linear subspaces of $X$. 
Then 
\begin{equation}
c(M^\perp,N^\perp) = c(M,N). 
\end{equation}
\end{theorem}
\begin{proof}
Applying \cref{l:key} to $(M,N)$ and to $(M^\perp,N^\perp)$, we get  
$c(M^\perp,N^\perp)\leq c(M,N)=c(M^{\perp\perp},N^{\perp\perp})
\leq c(M^\perp,N^\perp)$.
\end{proof}

\begin{remark}
In his proof of duality, Deutsch~\cite[Theorems~13 and~16]{Deutsch1995}
observes that $c(M,N)=1$ and $c(M^\perp,N^\perp)=1$ are each
equivalent to $M+N$ failing to be closed. For the remaining case
$c(M,N)<1$, he applies an elementary lemma due to Hundal
\cite[Lemma~14]{Deutsch1995}.
\cref{l:key} proves $c(M^\perp,N^\perp)\leq c(M,N)$ 
directly for all pairs, using Cauchy--Schwarz and 
the density identity \cref{e:density}. 
The importance of a positive Friedrichs angle
and its equivalence to closedness of the sum are also discussed in
\cite[Proposition~5.16(i)--(iii)]{BB1996}.

After splitting off the four intersections
$M\cap N$, $M\cap N^\perp$, $M^\perp\cap N$, and $M^\perp\cap N^\perp$,
Halmos gives block-matrix formulas for $P_M$ and $P_N$ on the remaining
summand, from which Friedrichs angle duality follows
\cite[page~381 and Theorem~2]{Halmos1969};
see B\"ottcher--Spitkovsky
\cite[Example~3.10]{BS2010} for the corresponding projection-norm formula.
Proofs using this representation also appear in Deng
\cite[Corollary~5]{Deng2007} and Zhang \cite[Corollary~2.5]{Zhang2013}.
\end{remark}

\Needspace{9\baselineskip}
We next recover the classical characterizations of closedness of the sum.

\begin{proposition}\label[proposition]{p:closed}
Let $E$ and $F$ be closed linear subspaces of $X$.
Then $E+F$ is closed if and only if $P_{F^\perp}(E)$ is closed. 
\end{proposition}
\begin{proof}
Let $z\in X$. 
Then 
$z\in E+F$ 
$\Leftrightarrow$ 
$(\exists\, e\in E)$ $z-e\in F = \ker P_{F^\perp}$
$\Leftrightarrow$ 
$(\exists\, e\in E)$ $P_{F^\perp}z=P_{F^\perp}e$
$\Leftrightarrow$ 
$P_{F^\perp}z\in P_{F^\perp}(E)$.
For $z\in F^\perp$, the equivalence just proved becomes 
$z\in (E+F)\cap F^\perp$
$\Leftrightarrow$
$z\in P_{F^\perp}(E)$.
Consequently,
\begin{equation*}
E+F=P_{F^\perp}^{-1}\big(P_{F^\perp}(E)\big)
\quad\text{and}\quad
P_{F^\perp}(E)=(E+F)\cap F^\perp.
\end{equation*}
We are now ready to prove the conclusion. 
If $E+F$ is closed, then $P_{F^\perp}(E)$ is closed as the intersection of two closed subspaces.
Conversely, if $P_{F^\perp}(E)$ is closed, then $E+F$ is closed as 
it is the inverse image of a closed set under the continuous projector $P_{F^\perp}$. 
\end{proof}

\begin{theorem}[Closedness and the Friedrichs angle]\label{t:closed}
Let $E$ and $F$ be closed linear subspaces of $X$.
Then the following are equivalent:
\begin{enumerate}
\item\label{t:closed1} $E+F$ is closed.
\item\label{t:closed2} $c(E,F)<1$.
\item\label{t:closed3} $E^\perp+F^\perp$ is closed.
\end{enumerate}
\end{theorem}
\begin{proof}
Set $D := E\cap(E\cap F)^\perp$ and consider 
the continuous linear operator
\begin{equation*}
T\colon D\to F^\perp\colon x\mapsto P_{F^\perp}x.
\end{equation*} 
Because $\ker T=D\cap F=\{0\}$, $T$ is injective. 
Since $E=D\oplus(E\cap F)$ and $P_{F^\perp}$ vanishes on $E\cap F$,
we have $\operatorname{ran}T=P_{F^\perp}(D)=P_{F^\perp}(E)$.
Moreover, Pythagoras yields
\begin{equation}\label{e:pythagoras}
(\forall x\in D)\quad
\norm{Tx}^2=\norm{x}^2-\norm{P_Fx}^2.
\end{equation}
Since $D$ and $F^\perp$ are Hilbert spaces and $T$ is injective,
the closed-range criterion \cite[Theorem~2.5]{AA2002} gives
$\operatorname{ran}T$ closed if and only if $T$ is bounded below.
(When $D=\{0\}$, the range is $\{0\}$ and the lower bound holds trivially.) 
As $\operatorname{ran}T=P_{F^\perp}(E)$, \cref{p:closed} shows that 
\begin{equation}
\label{sunday}
\text{$E+F$  is closed if and only if $T$ is bounded below.}
\end{equation}
We are now ready to tackle the equivalences. 

``\cref{t:closed1}$\Rightarrow$\cref{t:closed2}'':
Suppose first that $E+F$ is closed. By \cref{sunday}, $T$ is bounded below, 
i.e.,
$(\exists\, \alpha\in\left]0,1\right])$ 
$(\forall x\in D)$ 
$\norm{Tx}\geq \alpha \norm{x}$. 
By \cref{e:pythagoras},
$(\forall x\in D\cap B)$ 
$\norm{P_Fx}^2= \norm{x}^2-\norm{Tx}^2
\leq(1-\alpha^2)\norm{x}^2\leq 1-\alpha^2$. 
\cref{p:easy} now yields 
$c(E,F)\leq\sqrt{1-\alpha^2}<1$.

``\cref{t:closed1}$\Leftarrow$\cref{t:closed2}'':
Now suppose that $c(E,F)<1$. 
Using \cref{p:easy}, we get 
$(\forall x\in D)$ $\norm{P_Fx}\leq c(E,F)\norm{x}$.
Combining this with \cref{e:pythagoras} gives
$(\forall x\in D)$ 
$\norm{Tx}^2\geq \norm{x}^2-(c(E,F))^2\norm{x}^2$, i.e., 
\begin{equation}
(\forall x\in D)\quad \norm{Tx}\geq\sqrt{1-(c(E,F))^2}\,\norm{x}.
\end{equation}
Because $\sqrt{1-(c(E,F))^2}>0$, we see that $T$ is bounded below, 
and now \cref{sunday} yields the closedness of $E+F$. 

``\cref{t:closed2}$\Leftrightarrow$\cref{t:closed3}'':
Apply \cref{t:closed1}$\Leftrightarrow$\cref{t:closed2} to 
$(E^\perp,F^\perp)$
and use $c(E^\perp,F^\perp)=c(E,F)$ from \cref{t:duality}.
\end{proof}

\begin{remark}\label[remark]{r:closed-comparison}
Deutsch's proof of the closedness characterization of \cref{t:closed}
(see \cite[Theorems~12 and~13]{Deutsch1995}) uses weakly convergent subsequences
to deduce that $E+F$ is closed when $c(E,F)<1$.
For the converse, Deutsch uses continuity of an oblique projection.
% The proof of \cref{t:closed} instead uses a restricted orthogonal
% projection: the bounded inverse theorem supplies the lower bound,
% and Pythagoras translates it directly into $c(E,F)<1$.
In \cref{t:closed}, Pythagoras relates the cosine to a lower bound
for the restriction of $P_{F^\perp}$ to $E\cap(E\cap F)^\perp$.
Moreover, Deutsch uses the equivalence of closedness for $E+F$ and
$E^\perp+F^\perp$ \emph{before} proving angle duality, whereas in 
this manuscript angle
duality yields that equivalence.
\end{remark}

\medskip
\noindent\textbf{Acknowledgments.}
HHB and WMM were supported by Discovery Grants from the Natural Sciences
and Engineering Research Council of Canada (NSERC).

\medskip
\noindent\textbf{AI Statement.}
The authors used GPT-6.2 Astra to verify the proofs. 
It suggested the extension by continuity in the proof of \cref{l:key}, 
and made us aware of 
\cite{AA2002,BS2010,Deng2007,Halmos1969,Zhang2013}.

\end{document}